\documentclass[english]{amsart}
\usepackage[hmarginratio={1:1},vmarginratio={1:1},lmargin=60.0pt,tmargin=50.0pt]{geometry}
\usepackage[T1]{fontenc}
\usepackage[utf8]{inputenc}
\usepackage{csquotes}
\usepackage{float}
\usepackage{amsmath}
\usepackage{amsthm}
\usepackage{amssymb}
\usepackage{thmtools}
\usepackage{hyperref}
\usepackage{tikz}
\usetikzlibrary{arrows.meta}
\usepackage{xcolor}
\usepackage[style=alphabetic]{biblatex}
\usepackage{ytableau}
\usepackage{subcaption}
\usepackage{graphicx}

\definecolor{tomato}{RGB}{255,99,71}
\definecolor{orchid}{RGB}{143,40,194}
\definecolor{lava}{RGB}{207,16,32}
\definecolor{mydarkblue}{RGB}{10,10,170}
\definecolor{treegray}{gray}{0.88}
\definecolor{treegraylight}{gray}{0.96}

\makeatletter
\theoremstyle{plain}
\newtheorem{thm}{\protect\theoremname}[section]
\newtheorem*{thm*}{\protect\theoremname}
\theoremstyle{definition}
\newtheorem{example}[thm]{\protect\examplename}
\theoremstyle{plain}
\newtheorem{prop}[thm]{\protect\propositionname}
\theoremstyle{plain}

\theoremstyle{plain}
\newtheorem{lem}[thm]{\protect\lemmaname}
\theoremstyle{plain}
\newtheorem{conjecture}[thm]{\protect\conjecturename}
\theoremstyle{definition}
\newtheorem{problem}[thm]{\protect\problemname}
\theoremstyle{definition}

\theoremstyle{remark}
\newtheorem{rem}[thm]{\protect\remarkname}
\theoremstyle{definition}
\newtheorem{definition}[thm]{\protect\definitionname}

\makeatother

\usepackage{babel}
\providecommand{\conjecturename}{Conjecture}
\providecommand{\examplename}{Example}
\providecommand{\lemmaname}{Lemma}
\providecommand{\problemname}{Question}
\providecommand{\optproblemname}{Problem}
\providecommand{\propositionname}{Proposition}
\providecommand{\remarkname}{Remark}
\providecommand{\theoremname}{Theorem}
\providecommand{\corname}{Corollary}
\providecommand{\definitionname}{Definition}

\begin{document}
\title{Tensor product embeddings and support containment in affine type}

\author{Tom Goertzen and Sam Jeralds}
\address{T.G.: School of Mathematics and Statistics, University of Sydney, NSW 2006, Australia}
\email{tom.goertzen@sydney.edu.au}

\address{S.J.: School of Mathematics and Statistics, University of Sydney, NSW 2006, Australia}
\email{samuel.jeralds@sydney.edu.au}
\date{}
\begin{abstract}
We investigate a partial order on pairs of dominant integral weights with fixed sum, along which we conjecture module inclusion for the corresponding tensor products. For affine $\mathfrak{sl}_2$, we prove support containment of tensor products along this partial order. For general indecomposable symmetrizable Kac--Moody algebras, we also describe the equivalence classes defining the poset and establish saturated support containment for comparison with $(\Lambda,\Lambda)$ when the total weight is $2\Lambda$.
\end{abstract}

\subjclass[2020]{Primary 17B67; Secondary 17B10, 17B68}
\keywords{Affine Lie algebras, tensor products, support containment, saturated tensor cone, posets}

\maketitle

\section{Introduction}

Let $\mathfrak{g}$ be an indecomposable symmetrizable Kac--Moody algebra with dominant integral weights $P^+$. For $\lambda\in P^+$, write $L(\lambda)$ for the corresponding irreducible integrable highest weight module. We study the tensor semigroup of $\mathfrak{g}$ and the question of when one tensor product of such modules embeds into another. The main motivation for this work is the following conjecture, see \cite{ChariFourierSagaki2014,BiswalGaussent2025}.

\begin{conjecture}\label{TensorEmbed}
    Let $\lambda,\mu,\lambda',\mu'\in P^+$ with $\lambda+\mu=\lambda'+\mu'$ and
    \begin{equation}\label{eq:intro:order}
    \min\{\lambda(\beta^\vee),\mu(\beta^\vee)\}
    \leq\min\{\lambda'(\beta^\vee),\mu'(\beta^\vee)\}
    \end{equation}
    for every positive real coroot $\beta^\vee$. In this case, we write $(\lambda,\mu)\preceq(\lambda',\mu')$. Then there is an embedding
    \begin{equation}\label{eq:intro:embedding}
    L(\lambda)\otimes L(\mu)\hookrightarrow L(\lambda')\otimes L(\mu')
    \end{equation}
    of $\mathfrak{g}$-modules.
\end{conjecture}

\subsection{Main results}

The main theorem of this work establishes \textit{support containment} along $\preceq$ in affine type $A_1^{(1)}$ for all comparable pairs. 

\begin{thm}\label{thm:intro:support}
    Let $\mathfrak{g}=\widehat{\mathfrak{sl}}_2$ and $(\lambda,\mu)\preceq(\lambda',\mu')$. Then
    \[
    \operatorname{Supp}(\lambda,\mu)
    \subseteq\operatorname{Supp}(\lambda',\mu').
    \]
\end{thm}

Our proof combines Brown--Kumar's description of the $\delta$-maximal tensor product components with the unitary Virasoro action on the branching spaces \cite{BrownKumar2014}.
More generally, we have the following saturated support statement for pairs whose sum is twice a dominant integral weight.

\begin{prop}\label{prop:intro:midpoint}
    Let $\lambda,\mu,\Lambda\in P^+$ satisfy $\lambda+\mu=2\Lambda$. Then $(\lambda,\mu)\preceq(\Lambda,\Lambda)$ and
    \[
    \operatorname{Supp}_{\mathrm{sat}}(\lambda,\mu)
    \subseteq\operatorname{Supp}_{\mathrm{sat}}(\Lambda,\Lambda).
    \]
\end{prop}

In Section~\ref{sec:poset}, we study the quotient poset defined by $\preceq$ and ask whether other partial orders on pairs of weights give sufficient conditions for module inclusion. Proposition~\ref{prop:intro:midpoint} shows that the class of $(\Lambda,\Lambda)$ is a maximum when the total is $2\Lambda$. In general, a unique maximum does not exist, see Example~\ref{ex:poset:affine-a1}.

Motivated by this example, we also introduce the ``small order'' in affine type (Definition~\ref{smallorder}), which contains the comparisons in $\preceq$ and requires only finitely many tests. Computations suggest that module inclusion should also hold along the small order.

\subsection{Background and history}

Conjecture \ref{TensorEmbed} originates in finite type $A$. Here, dominant integral weights of $\mathfrak{sl}_n$ can be identified with partitions having at most $n-1$ nonzero parts, which we write as $\lambda=(\lambda_1,\ldots,\lambda_n)$ with $\lambda_n=0$. For two such partitions, set
\[
\Pi(\lambda,\mu)=\left  \{x\in\mathbb{Z}^n\ \middle|\
\min\{\lambda_i-\lambda_j,\mu_i-\mu_j\}\leq x_i-x_j\leq\max\{\lambda_i-\lambda_j,\mu_i-\mu_j\} ,\quad 1\leq i<j\leq n
\right \}.
\]
Under the fixed-sum condition $\lambda+\mu=\lambda'+\mu'$, condition~\eqref{eq:intro:order} is equivalent to
\begin{equation*}\tag{$1'$}\label{eq:intro:lpp-order}
\lambda',\mu'\in\Pi(\lambda,\mu).
\end{equation*}

The conjecture of Lam--Postnikov--Pylyavskyy \cite{LamPostnikovPylyavskyy2007}, first stated explicitly by Dobrovolska--Pylyavskyy \cite{DobrovolskaPylyavskyy2007},
asserts that these conditions imply that
\begin{equation*}\tag{$2'$}\label{eq:intro:schur}
s_{\lambda'}(x_1,\ldots,x_n)s_{\mu'}(x_1,\ldots,x_n)
-s_{\lambda}(x_1,\ldots,x_n)s_{\mu}(x_1,\ldots,x_n)
\end{equation*}
is Schur positive, where $s_\lambda$ denotes the Schur polynomial associated to $\lambda$. The character interpretation of Schur polynomials makes this equivalent to~\eqref{eq:intro:embedding} for $\mathfrak{g}=\mathfrak{sl}_n$. Equivalently,
\[
c_{\lambda,\mu}^{\nu}\leq c_{\lambda',\mu'}^{\nu}
\]
for every partition $\nu$ with at most $n$ parts, where $c_{\lambda,\mu}^{\nu}$ are the Littlewood--Richardson coefficients.

Lam--Postnikov--Pylyavskyy \cite{LamPostnikovPylyavskyy2007} proved Schur positivity for row-shuffled partitions. Chari--Fourier--Sagaki \cite{ChariFourierSagaki2014} showed that the fixed-sum poset has a unique maximum in finite type $A$. Under the above identification, this maximum is obtained by row-shuffling the conjugate partitions and conjugating back. Thus the result of Lam--Postnikov--Pylyavskyy gives module inclusion for comparisons with this maximum. Dobrovolska--Pylyavskyy \cite{DobrovolskaPylyavskyy2007} proved support containment along the order. Finally, Speyer \cite{Speyer2026} proved the full conjecture in finite type $A$.

Chari--Fourier--Sagaki \cite{ChariFourierSagaki2014} formulated the conjecture for arbitrary finite-dimensional simple Lie algebras. They proved that dimensions increase along the order, and established the full conjecture when the total weight is a multiple of a minuscule fundamental weight. Barth--Kus \cite{BarthKus2022} studied a stronger conjecture on defining relations of fusion products which implies the tensor product conjecture. They proved this in types $A_2$ and $C_2$, and under additional hypotheses in type $G_2$.

A formulation of Conjecture~\ref{TensorEmbed} for symmetrizable Kac--Moody algebras also appears in \cite[Question~1]{BiswalGaussent2025}, using the equivalent inequalities involving absolute differences of coroot evaluations. Biswal and the second author \cite[Section~1.3]{BiswalJeralds2026} consider such comparisons for multiples of the Weyl vector $\rho$.

\subsection{Structure of the paper}

Section~\ref{sec:prelim} recalls the required preliminaries. In Section~\ref{sec:poset}, we study the pair poset and compare it with support and saturated support containment and module inclusion in an affine $\mathfrak{sl}_2$ example. Finally, Section~\ref{sec:affine-sl2} proves Theorem~\ref{thm:intro:support}.

\section{Preliminaries}\label{sec:prelim}

In this section, we briefly set up the notational conventions that will be needed for the remainder of the paper, as well as introduce key results on tensor product decompositions, saturated tensor cones, and their interplay with the Virasoro algebra. Much of this has been covered in detail in the literature \cite{KacWakimoto, BrownKumar2014, Ressayre2022, JeraldsKumar1, JeraldsKumar2}, so we provide only an overview of the necessary results here with references. We base our notational conventions primarily on \cite{Kac90}, and will use this without much additional commentary.  

\subsection{Kac-Moody Lie Algebras}

While we focus primarily on the case of untwisted affine Kac-Moody Lie algebras, many of the conjectures and structural properties in the next section can be defined in the more general setting of symmetrizable Kac-Moody Lie algebras. To this end, let $A=(a_{ij})$ be a symmetrizable generalized Cartan matrix, and $\mathfrak{g}=\mathfrak{g}(A)$ the associated Kac-Moody Lie algebra over $\mathbb{C}$. We assume that $\mathfrak{g}$ is indecomposable, so has connected Dynkin diagram.

Let $\mathfrak{h} \subseteq \mathfrak{g}$ be the Cartan subalgebra, and $\{\alpha^\vee_i\} \subset \mathfrak{h}$ a choice of simple coroots such that $\mathfrak{h}':=[\mathfrak{g},\mathfrak{g}]\cap \mathfrak{h}=\mathrm{span}\{\alpha_i^\vee\}$. For this choice, let $\{\alpha_i\}\subseteq \mathfrak{h}^\ast$ be the corresponding simple roots, such that the pairing is given by $\alpha_i(\alpha_j^\vee)=a_{ji}$. Let $W=\langle s_i \rangle$ be the Weyl group of $\mathfrak{g}$, generated by simple reflections $s_i$ associated to the simple roots $\alpha_i$. We denote by $Q$ (resp., $Q^\vee$) the root (resp., coroot) lattice given by $\bigoplus \mathbb{Z}\alpha_i \subseteq \mathfrak{h}^\ast$ (resp., $\bigoplus \mathbb{Z}\alpha_i^\vee \subseteq \mathfrak{h}$).  

We also, consistent with this choice of simple roots, let $\Phi \subseteq \mathfrak{h}^\ast$ be the root system of $\mathfrak{g}$, with positive (resp., negative) roots $\Phi^+$ (resp., $\Phi^-$). The set of roots $\Phi$ also decomposes into the subsets of real and imaginary roots, $\Phi=\Phi_{re} \sqcup \Phi_{im}$, where $\Phi_{re}$ are those roots $\beta \in \Phi$ such that $\beta = w(\alpha_i)$ for some $w \in W$ and $\alpha_i$ a simple root, and $\Phi_{im}:=\Phi \backslash \Phi_{re}$. Of particular importance are the positive real roots, $\Phi^+_{re}=\Phi^+ \cap \Phi_{re}$. 

Finally, we denote by $P \subseteq \mathfrak{h}^\ast$ the integral weight lattice associated to $\mathfrak{g}$, with dominant integral weights $P^+=\{\lambda \in P: \lambda(\alpha_i^\vee) \in \mathbb{Z}_{\geq 0} \}$. We fix fundamental weights $\Lambda_i \in P^+$ with $\Lambda_i(\alpha_j^\vee)=\delta_{i,j}$, the Kronecker delta. Unlike finite-dimensional semisimple Lie algebras, the fundamental weights need not form a basis of $\mathfrak{h}^\ast$; we denote by $P^+_{sing} \subseteq \mathfrak{h}^\ast$ the $W$-invariant elements: $w(\lambda)=\lambda$ for all $w \in W$. Equivalently, $\lambda(\alpha_i^\vee)=0$ for all simple coroots $\alpha_i^\vee$. Note that, by our conventions, $P^+_{sing} \subseteq P^+$. 

For every $\lambda \in P^+$, we have the associated irreducible, highest-weight representation $L(\lambda)$. These are typically infinite-dimensional; if $\mathfrak{g}$ is not of finite type, then $L(\lambda)$ is finite-dimensional (and in fact one-dimensional) if and only if $\lambda \in P^+_{sing}$.

\subsection{Affine Lie algebras}
We next specialize to the case where $\mathfrak{g}$ is an untwisted affine Kac-Moody Lie algebra, or affine Lie algebra for short. While we preserve all of the notation above for this setting (treating $\mathfrak{g}$ as a Kac-Moody algebra associated to an indecomposable affine generalized Cartan matrix), we simultaneously use the loop algebra construction associated to $\mathfrak{g}$. Specifically, let $\mathring{\mathfrak{g}}$ be a finite-dimensional simple Lie algebra. Then the affine Lie algebra $\mathfrak{g}$ can be constructed from $\mathring{\mathfrak{g}}$ via 
$$
\mathfrak{g}=\mathring{\mathfrak{g}} \otimes_\mathbb{C} \mathbb{C}[t,t^{-1}] \oplus (\mathbb{C}d + \mathbb{C}K),
$$
where $\mathring{\mathfrak{g}}\otimes_\mathbb{C} \mathbb{C}[t,t^{-1}]$ is the loop algebra associated to $\mathring{\mathfrak{g}}$, $d$ is the derivation element, and $K$ is the canonical central element. With this presentation, the Cartan subalgebra $\mathfrak{h}$ is given by 
$$
\mathfrak{h}=\mathring{\mathfrak{h}} \oplus (\mathbb{C}d + \mathbb{C}K)
$$
where $\mathring{\mathfrak{h}}$ is the Cartan subalgebra of $\mathring{\mathfrak{g}}$. Similarly, we have the dual Cartan subalgebra
$$
\mathfrak{h}^\ast=\mathring{\mathfrak{h}}^\ast \oplus (\mathbb{C}\delta + \mathbb{C} \Lambda_0)
$$
where $\delta$ is dual to $d \in \mathfrak{h}$ and $\Lambda_0$ is the fundamental weight associated to the ``affine node'' of the Dynkin diagram, using standard labeling conventions. Then $\mathfrak{g}$ has simple roots $\{\alpha_0, \alpha_1, \dots, \alpha_n\}$ where $\alpha_i$, $i \geq 1$, correspond to the simple roots of $\mathring{\mathfrak{g}}$. The positive roots $\Phi^+$ then decompose as 
$$
\begin{aligned}
    \Phi^+_{re}&=\{\gamma+k\delta | \gamma \in \mathring{\Phi}^+, k \geq 0\} \sqcup \{-\gamma+k\delta | \gamma \in \mathring{\Phi}^+, k \geq 1\} \\
    \Phi^+_{im}&=\{k \delta | k \geq 1\},
\end{aligned}
$$
where $\mathring{\Phi}^+$ are the positive roots of $\mathring{\mathfrak{g}}$. 

The dominant integral weights $P^+$ for $\mathfrak{g}$ are given by 
$$
P^+=\left(\bigoplus_{i \geq 0} \mathbb{Z}_{\geq 0} \Lambda_i\right) + \mathbb{C}\delta,
$$
with $P^+_{sing}=\mathbb{C}\delta$. For such a dominant weight $\nu$, we call $\nu(d)$ its degree and $\nu(K)$ its level. For $\lambda,\mu\in P^+$ with $\nu(K)= \lambda(K)+\mu(K)$ in dominance order, we say the depth of $\nu$ below $\lambda+\mu$ is $(\lambda+\mu)(d)-\nu(d)$. Thus $\lambda+\mu-r\delta$ has depth $r$.

\begin{rem}
    While algebraically, allowing complex multiples of $\delta$ is valid, throughout we will restrict all dominant weights to be in the ``$\mathbb{Z}$-lattice'' $$\left(\bigoplus_{i \geq 0} \mathbb{Z}_{\geq 0} \Lambda_i\right) + \mathbb{Z}\delta.$$
\end{rem}

\subsection{The saturated tensor cone}

For $\mathfrak{g}$ a symmetrizable Kac-Moody Lie algebra, the tensor product decomposition problem asks, for fixed dominant integral weights $\lambda, \mu \in P^+$, which dominant integral weights $\nu \in P^+$ satisfy $L(\nu) \subseteq L(\lambda) \otimes L(\mu)$. More generally, one can ask about the multiplicities 
$$
c_{\lambda,\mu}^\nu:=\dim \mathrm{Hom}_{\mathfrak{g}}(L(\nu), L(\lambda) \otimes L(\mu)).
$$
As a consequence of the Borel-Weil theorem (cf. \cite{KumarBook}), the set of triples $(\lambda, \mu, \nu)$ with $c_{\lambda, \mu}^\nu \neq 0$ forms a semigroup, the \textit{tensor semigroup}
$$
\overline{\Gamma}_3=\overline{\Gamma}_3(\mathfrak{g}):=\{(\lambda, \mu, \nu) \in (P^+)^3: L(\nu) \subseteq L(\lambda) \otimes L(\mu)\}.
$$
Even for finite-dimensional, semisimple Lie algebras $\mathfrak{g}$, this semigroup is poorly understood; for example, an open question is to describe the generators of this semigroup for $\mathfrak{g}=\mathfrak{sl}_n(\mathbb{C})$. 

Instead, one can replace this semigroup with its better-understood rationalization, the \textit{saturated tensor semigroup} or \textit{saturated tensor cone} $\Gamma_3=\Gamma_3(\mathfrak{g})$, given by 
$$
\Gamma_3:=\{(\lambda, \mu, \nu) \in (P^+)^3: L(N\nu) \subseteq L(N\lambda) \otimes L(N\mu) \text{ for some }N>0\}.
$$
In contrast to $\overline{\Gamma}_3$, when $\mathfrak{g}$ is a finite-dimensional semisimple Lie algebra, the rational generators, or extremal rays, of $\Gamma_3$ are understood \cite{BelkaleKiers1}, and the entire cone itself is optimally described by a set of inequalities; see Kumar's survey \cite{KumarSurvey} for a comprehensive treatment of the inequalities in the finite-dimensional setting. 

In the symmetrizable setting, Brown and Kumar \cite{BrownKumar2014} extended the saturated tensor cone inequalities to this generality and proved that they were necessary; that their list of inequalities is sufficient is still open in general. However, Ressayre \cite{Ressayre2022} proved that in the case when $\mathfrak{g}$ is an untwisted affine Lie algebra, Brown and Kumar's inequalities are also sufficient. Like the finite-dimensional case, these inequalities rely on geometric invariant theory, in particular the Hilbert-Mumford criterion for semistability, along with the Schubert calculus of the associated flag variety. We give a brief overview of these inequalities next, to set up the notation and conventions that will be used in later arguments, and refer to \cite{BrownKumar2014} for the full treatment of the necessary geometry. 

Let $G^{min}$ be the ``minimal'' Kac-Moody group with Lie algebra $\mathfrak{g}$, and $B$ the standard Borel subgroup of $G^{min}$. Let $P \supset B$ be a standard parabolic subgroup of $G^{min}$. To these, we can associate the complete flag variety $X:=G^{min}/B$ and partial flag variety $X_P:=G^{min}/P$. Let $W_P$ be the parabolic subgroup of $W$, which is the Weyl group of the Levi subgroup $L \subseteq P$, and $W^P$ the set of minimal-length representatives in $W/W_P$. Then for $w \in W$ we have the finite-dimensional Schubert variety 
$$
X_w:=\overline{BwB/B} \subseteq X, 
$$
and similarly for $w \in W^P$ and $X_{w,P}=\overline{BwP/P} \subseteq X_P$. 

Denote by $\{\varepsilon^w\}_{w \in W}$ the Schubert basis of $H^\ast(X, \mathbb{Z})$ dual to the basis of singular homology given by the fundamental classes of $X_w$. Then the projection map $X \to X_P$ produces an injective homomorphism 
$$
H^\ast(X_P, \mathbb{Z}) \to H^\ast(X,\mathbb{Z})
$$
sending $\varepsilon^w_P \mapsto \varepsilon^w$, where $\{\varepsilon^w_P\}_{w \in W^P}$ is the similarly-defined Schubert basis of $H^\ast(X_P, \mathbb{Z})$. 

Finally, following the work of Belkale and Kumar in the finite-dimensional case \cite{BelkaleKumar}, Brown and Kumar \cite{BrownKumar2014} define a deformed product $\odot_0$ on $H^\ast(X_P,\mathbb{Z})$ which is associative and commutative. This product, motivated by the geometric notion of ``Levi-movability,'' gives in the affine Lie algebra setting (and conjecturally in all symmetrizable types) the controlling data for the inequalities describing $\Gamma_3$, as in the following theorem (cf. \cite{Ressayre2022}). 

\begin{thm}\label{AffineCone}
    Let $\mathfrak{g}$ be an untwisted affine Lie algebra, and let $(\lambda, \mu, \nu)\in (P^+)^3$ such that $\lambda+\mu-\nu \in Q$ and neither $\lambda$ nor $\mu$ is in $P^+_{sing}$. Then the following are equivalent:
    \begin{enumerate}
        \item $(\lambda, \mu, \nu) \in \Gamma_3$ 
        \item $\nu(K)=\lambda(K)+\mu(K)$, and for all maximal parabolic subgroups $P \subseteq G^{min}$ and triples $(w_1, w_2, w_3) \in (W^P)^3$ such that $\varepsilon^{w_3}_P$ appears with coefficient $1$ in $\varepsilon^{w_1}_P \odot_0 \varepsilon^{w_2}_P$, the following inequality holds:
        $$
        \lambda(w_1 x_P)+\mu(w_2 x_P)-\nu(w_3 x_P) \geq 0,
        $$
        where $x_P\in \mathfrak{h}$ is the fundamental coweight corresponding to the unique simple root not in the Levi of $P$. 
    \end{enumerate}
\end{thm}

\subsection{\texorpdfstring{$\delta$}{delta}-strings, Virasoro algebras and the Goddard-Kent-Olive construction}

In this section, we restrict to the case when $\mathfrak{g}$ is an untwisted affine Lie algebra. Recall that $\delta \in \mathfrak{h}^\ast$ is the basic imaginary root. We collect here the key results relating the weights appearing in $L(\lambda)$ and irreducible summands appearing in $L(\lambda) \otimes L(\mu)$ and translations by $\delta$ along ``$\delta$-strings.'' The former can be found in \cite[Chapter 11 and 12]{Kac90}. The latter, relying on the Goddard-Kent-Olive construction of the Virasoro algebra, is now well-established in the literature (see, for example, \cite{KacWakimoto, BrownKumar2014, Ressayre2022, JeraldsKumar1, JeraldsKumar2}, among other resources). 

Fix a dominant integral weight $\lambda \in P^+$. This has a weight decomposition under the action of $\mathfrak{h}$ given by 
$$
L(\lambda) = \bigoplus_{\mu \in P} L(\lambda)_\mu
$$
for $L(\lambda)_\mu$ the weight space associated to $\mu \in P.$ Denote by $P(\lambda)$ the weights of $L(\lambda)$; that is, 
$$
P(\lambda)=\{\mu \in P: L(\lambda)_\mu \neq 0\}.
$$
This is a $W$-invariant subset of $\mathfrak{h}^\ast$, and can be described precisely via 
$$
P(\lambda)=\mathrm{conv}_\mathbb{Q}\{w \lambda\}_{w \in W} \cap (\lambda+Q).
$$
\begin{definition}
    A weight $\mu \in P(\lambda)$ is called $\delta$-maximal if $\mu+k\delta \not \in P(\lambda)$ for any $k \geq1$. 
\end{definition}
Denote by $P_{max}(\lambda)$ the set of $\delta$-maximal weights; as $\delta$ is $W$-fixed, the set $P_{max}(\lambda)$ is $W$-invariant. And, as every $\mu \in P(\lambda)$ is in the orbit of a dominant integral weight $\overline{\mu}\in P(\lambda) \cap P^+$, and weight space dimensions are preserved under $W$-translates, we can further restrict to the dominant $\delta$-maximal weights 
$$
P^+_{max}(\lambda):=P_{max}(\lambda) \cap P^+
$$
with no loss of information. Important to applications of representation theory to the study of modular forms and conformal field theory are the string functions $t \mapsto \dim L(\lambda)_{\mu-t\delta}$ for $t \in \mathbb{Z}_{\geq 0}$ for various $\mu \in P^+_{max}(\lambda)$. The following proposition is taken from \cite{Kac90} and makes the study of these string functions reasonable. 

\begin{prop}
    Let $\lambda \in P^+$, $\lambda \not \in P^+_{sing}$. Then for any $\mu \in P(\lambda)$, we have $\mu-k\delta \in P(\lambda)$ for all $k \geq 0$. 
\end{prop}

We are now interested in a variation of these $\delta$-strings, but for irreducible representations appearing in $L(\lambda) \otimes L(\mu)$. Unfortunately, it is \textbf{not} the case that $$
(\lambda, \mu, \nu) \in \overline{\Gamma}_3 \implies (\lambda, \mu, \nu-k\delta) \in \overline{\Gamma}_3 \text{ for all } k \geq 0. 
$$
However, when both factors have positive level, the only possible exception is the $k=1$ case. This follows from the action of the Virasoro algebra on $L(\lambda) \otimes L(\mu)$ via the Goddard-Kent-Olive (GKO) construction. We start first with an analogous definition of $\delta$-maximality. 

\begin{definition}
    Let $\lambda, \mu, \nu \in P^+$. We say that $L(\nu)$ is a $\delta$-maximal component of $L(\lambda) \otimes L(\mu)$ if $L(\nu) \subseteq L(\lambda) \otimes L(\mu)$ but $L(\nu+k\delta) \not \subseteq L(\lambda) \otimes L(\mu)$ for any $k \geq 1$. 
\end{definition}

When both factors have positive level, it follows from \cite[Lecture~10]{KacRaina} that the representation $L(\lambda) \otimes L(\mu)$ is a unitarizable module for the Virasoro algebra $Vir=\langle L_k^{GKO}, c \rangle$ with nonzero central charge, and further we have that $[L_k^{GKO}, \mathfrak{g}']=0$ for all $k \in \mathbb{Z}$ and $\mathfrak{g}'=[\mathfrak{g},\mathfrak{g}]$. Thus, for any $L(\nu)$ a $\delta$-maximal component of $L(\lambda) \otimes L(\mu)$, the Virasoro algebra under this construction stabilizes the $\mathfrak{g}'$-isotypic component 
$$
\sum_{k \geq 0} L(\nu-k\delta)^{m_k} \subseteq L(\lambda) \otimes L(\mu),
$$
where $m_k:=\mathrm{mult}(L(\nu-k\delta), L(\lambda) \otimes L(\mu))$. The main technical consequence is summarized in the following proposition; see for example \cite[Section~3]{JeraldsKumar1} for more detailed discussion and proofs. 

\begin{prop} \label{GKO}
    Let $\lambda, \mu \in P^+$ with levels $\lambda(K)=l>0$, $\mu(K)=m >0$. Let $\nu \in P^+$ be such that $L(\nu)$ is a $\delta$-maximal component in $L(\lambda) \otimes L(\mu)$. Then
    \begin{enumerate}
        \item If $\frac{(\lambda|\lambda+2\rho)}{l+h^\vee}+\frac{(\mu|\mu+2\rho)}{m+h^\vee}-\frac{(\nu|\nu+2\rho)}{l+m+h^\vee} \neq 0$, then $L(\nu-k\delta) \subseteq L(\lambda) \otimes L(\mu)$ for all $k \geq 0$. 
        \item Else, $L(\nu-k\delta)\subseteq L(\lambda)\otimes L(\mu)$ for $k=0$ and for every $k\geq2$.
    \end{enumerate}
    where $h^\vee$ is the dual Coxeter number for $\mathfrak{g}$ and $( \cdot | \cdot )$ is the normalized invariant form on $\mathfrak{h}^\ast$. 
\end{prop}

The consequence of this proposition is that, to demonstrate that a component $L(\nu-k\delta)$ appears in some tensor product of the form $L(\lambda) \otimes L(\mu)$, it suffices to check (1) that this is true for the $\delta$-maximal component on this string, and (2) that the lowest Virasoro conformal weight is nonzero. We will make use of this approach to demonstrate support containments.

\section{Poset Structure}\label{sec:poset}

In this section, we define a preorder on pairs of dominant integral weights with a fixed sum. After passing to equivalence classes, this gives a partial order. In this and the following section, we investigate how this order relates to tensor product embeddings.

Throughout this section, let $\mathfrak{g}$ be an indecomposable symmetrizable Kac--Moody algebra, with weight lattice $P$, dominant integral weights $P^+$, and simple coroots $\alpha_i^\vee$, $i\in I$. For $\eta\in P^+$, set
\[
\mathcal{P}(\eta)=\{(\lambda,\mu)\in P^+\times P^+\mid \lambda+\mu=\eta\}.
\]
Our study is motivated by the following question.

\begin{problem}
    Given $(\lambda,\mu),(\lambda',\mu')\in\mathcal{P}(\eta)$, can one decide combinatorially whether
    \[
    L(\lambda)\otimes L(\mu)\hookrightarrow L(\lambda')\otimes L(\mu')
    \]as $\mathfrak{g}$-modules?
\end{problem}

Even when $\mathfrak{g}$ is a finite-dimensional simple Lie algebra, this question is challenging; for $\mathfrak{sl}_n$, Conjecture \ref{TensorEmbed} proven by Speyer \cite{Speyer2026} provides only a sufficient condition. It is possible that a complete, uniform characterization of tensor product embeddings is intractable. 

A weaker goal is to compare which irreducible constituents occur in each tensor product. Write
\[
\operatorname{Supp}(\lambda,\mu)
=\{\nu\in P^+\mid (\lambda,\mu,\nu)\in\overline{\Gamma}_3\},
\]
the support of the tensor product $L(\lambda) \otimes L(\mu)$. Then we can ask the similar question:
\begin{problem}\label{SuppContQ}
    Given two pairs in $\mathcal{P}(\eta)$, can one decide combinatorially whether
    \[
    \operatorname{Supp}(\lambda,\mu)\subseteq\operatorname{Supp}(\lambda',\mu')?
    \]
\end{problem}

By replacing the tensor semigroup with its saturation, we could also consider the problem of determining so-called saturated supports. Write
\[
\operatorname{Supp}_{\mathrm{sat}}(\lambda,\mu)
=\{\nu\in P^+\mid (\lambda,\mu,\nu)\in\Gamma_3\}.
\]

\begin{problem}\label{SatSuppContQ}
    Given two pairs in $\mathcal{P}(\eta)$, can one decide combinatorially whether
    \[
    \operatorname{Supp}_{\mathrm{sat}}(\lambda,\mu)
    \subseteq\operatorname{Supp}_{\mathrm{sat}}(\lambda',\mu')?
    \]
\end{problem}

As the saturated tensor cone is governed by explicit linear inequalities (for $\mathfrak{g}$ finite-dimensional or affine, and conjecturally in all types), deriving sufficient conditions to Question \ref{SatSuppContQ} is a reasonable first proxy for understanding tensor product embeddings in general. This was the approach taken in \cite{DobrovolskaPylyavskyy2007}, which also gave sufficient conditions for Question \ref{SuppContQ} for $\mathfrak{sl}_n$ due to the saturation theorem of Knutson-Tao \cite{KnutsonTao}.

Taking this approach, we study sufficient conditions through a preorder on $\mathcal{P}(\eta)$. Recall that a preorder is a reflexive and transitive relation. A partial order is additionally antisymmetric. We refer to a partially ordered set as a poset. Every preorder induces a partial order on its equivalence classes.

\begin{definition}
    For $(\lambda,\mu),(\lambda',\mu')\in\mathcal{P}(\eta)$, write $(\lambda,\mu)\preceq(\lambda',\mu')$ if
    \[
    \min\{\lambda(\beta^\vee),\mu(\beta^\vee)\}
    \leq\min\{\lambda'(\beta^\vee),\mu'(\beta^\vee)\}
    \]
    for every $\beta\in\Phi^+_{re}$.
\end{definition}

The fixed-sum condition gives the following equivalent formulations of $\preceq$.

\begin{lem}\label{lem:poset:formulations}
    For two pairs in $\mathcal{P}(\eta)$, the following are equivalent:
    \begin{enumerate}
        \item $(\lambda,\mu)\preceq(\lambda',\mu')$.
        \item $|(\lambda-\mu)(\beta^\vee)|\geq|(\lambda'-\mu')(\beta^\vee)|$ for every $\beta\in\Phi^+_{re}$.
        \item $\lambda(\beta^\vee)\mu(\beta^\vee)\leq\lambda'(\beta^\vee)\mu'(\beta^\vee)$ for every $\beta\in\Phi^+_{re}$.
    \end{enumerate}
\end{lem}

\begin{proof}
    This follows straight from the fact that given non-negative numbers $l,m,l',m'$ with $l+m=l'+m'$, we have 
    \[
    \min\{l,m\}\leq \min\{l',m'\} \Leftrightarrow |l-m|\geq|l'-m'| \Leftrightarrow lm\leq l'm'.
    \]
\end{proof}

We write $(\lambda,\mu)\sim(\lambda',\mu')$ if both $(\lambda,\mu)\preceq(\lambda',\mu')$ and $(\lambda',\mu')\preceq(\lambda,\mu)$. To describe these equivalence classes, recall that
\[
P^+_{sing}=\{\tau\in P\mid \tau(\alpha_i^\vee)=0\text{ for all }i\in I\}.
\]

The proof of the following lemma generalizes the argument of \cite[Sec. 5.5]{ChariFourierSagaki2014} to arbitrary symmetrizable Kac--Moody algebras. For this, recall the notion of the Dynkin diagram $\mathcal{D}$ associated to $\mathfrak{g}$ via its Cartan matrix. The vertices of $\mathcal{D}$ are the nodes $I$, and two nodes $i,j\in I$ are connected by an edge if and only if $a_{ij}\neq 0$, see \cite[Sec. 4.7]{Kac90}. A path in $\mathcal{D}$ is a sequence of nodes $i_0,i_1,\ldots,i_k$ such that $i_j$ and $i_{j+1}$ are connected by an edge for all $j=0,\ldots,k-1$. A path is minimal if it has minimal length among all paths connecting the same endpoints.

\begin{lem}\label{lem:poset:equivalence}
    For two pairs in $\mathcal{P}(\eta)$, we have $(\lambda,\mu)\sim(\lambda',\mu')$ if and only if there exists $\tau\in P^+_{sing}$ such that
    \[
    (\lambda',\mu')=(\lambda+\tau,\mu-\tau)
    \quad\text{or}\quad
    (\lambda',\mu')=(\mu-\tau,\lambda+\tau).
    \]
\end{lem}

\begin{proof}
    Suppose $(\lambda,\mu)\sim(\lambda',\mu')$ and set $\nu=\lambda-\mu$ and $\nu'=\lambda'-\mu'$. By Lemma~\ref{lem:poset:formulations}\textup{(2)}, we have
    \[
    |\nu(\beta^\vee)|=|\nu'(\beta^\vee)|
    \]
    for every $\beta\in\Phi^+_{re}$. In particular, at each simple coroot the evaluations agree up to a sign. We show that this sign can be chosen consistently across the simple coroots. Suppose $\nu\neq\nu'$ and that both signs occur at simple coroot evaluations. Since the Dynkin diagram $\mathcal{D}$ is connected, there is a path between two vertices corresponding to opposite signs. Among all such paths, choose one of minimal length, written $i_0,i_1,\ldots,i_k$, with
    \[
    \nu(\alpha_{i_0}^\vee)=\nu'(\alpha_{i_0}^\vee)\neq0,
    \qquad
    \nu(\alpha_{i_k}^\vee)=-\nu'(\alpha_{i_k}^\vee)\neq0.
    \]
    Minimality implies that $\nu(\alpha_{i_r}^\vee)=\nu'(\alpha_{i_r}^\vee)=0$ for $0<r<k$, since otherwise there would be a shorter path between vertices with opposite signs. It also implies that no non-consecutive vertices of the path are adjacent. Consider the real coroot
    \[
    \beta^\vee=s_{i_k}\cdots s_{i_1}(\alpha_{i_0}^\vee)
    =\sum_{r=0}^k c_r\alpha_{i_r}^\vee.
    \]
    Successive reflections give $c_0=1$ and
    \[
    c_r=-c_{r-1}\alpha_{i_r}(\alpha_{i_{r-1}}^\vee)>0,
    \qquad 1\leq r\leq k,
    \]
    because the new vertex is adjacent only to the preceding vertex among those already encountered. Thus $\beta^\vee$ is positive. The vanishing of the interior evaluations gives
    \[
    \begin{aligned}
    \nu(\beta^\vee)&=\nu'(\alpha_{i_0}^\vee)-c_k\nu'(\alpha_{i_k}^\vee),\\
    \nu'(\beta^\vee)&=\nu'(\alpha_{i_0}^\vee)+c_k\nu'(\alpha_{i_k}^\vee).
    \end{aligned}
    \]
    Since $c_k\nu'(\alpha_{i_0}^\vee)\nu'(\alpha_{i_k}^\vee)\neq0$, these evaluations have different absolute values, a contradiction. Hence, after possibly interchanging $\lambda'$ and $\mu'$, we have $\nu(\alpha_i^\vee)=\nu'(\alpha_i^\vee)$ for every $i\in I$. The fixed-sum condition gives $2(\lambda'-\lambda)=\nu'-\nu$, so $\tau=\lambda'-\lambda\in P^+_{sing}$. Hence $(\lambda',\mu')=(\lambda+\tau,\mu-\tau)$, up to interchanging the factors. Finally, elements of $P^+_{sing}$ vanish on all real coroots, so transferring such an element between the factors does not change their coroot evaluations. Interchanging the factors does not change their minima either. 
\end{proof}

The elements of $P^+_{sing}$ are precisely the highest weights of the one-dimensional $\mathfrak{g}$-modules. In affine type, $P^+_{sing}=\mathbb{C}\delta$. Together with the preceding lemma, \cite[Theorem 3]{VenkateshViswanath2012} gives the following identification.

\begin{thm}
    For two pairs in $\mathcal{P}(\eta)$, we have
    \[
    L(\lambda)\otimes L(\mu)\cong L(\lambda')\otimes L(\mu')
    \quad\Longleftrightarrow\quad
    (\lambda,\mu)\sim(\lambda',\mu').
    \]
\end{thm}

From now on, we work with the quotient poset $\mathcal{P}(\eta)/\!\sim$ and use the same notation for a pair and its equivalence class. In finite type $A$, this poset has been studied in \cite{ChariFourierSagaki2014,LamPostnikovPylyavskyy2007}. It has a unique maximum, as described in the introduction. For a total of the form $2\Lambda$, a maximum exists more generally.

\begin{prop}
    Let $\Lambda\in P^+$ and $(\lambda,\mu)\in\mathcal{P}(2\Lambda)$. Then
    \[
    (\lambda,\mu)\preceq(\Lambda,\Lambda)
    \qquad\text{and}\qquad
    \operatorname{Supp}_{\mathrm{sat}}(\lambda,\mu)
    \subseteq\operatorname{Supp}_{\mathrm{sat}}(\Lambda,\Lambda).
    \]
\end{prop}

\begin{proof}
    For every $\beta\in\Phi^+_{re}$, we have
    \[
    \min\{\lambda(\beta^\vee),\mu(\beta^\vee)\}
    \leq\frac{(\lambda+\mu)(\beta^\vee)}{2}
    =\Lambda(\beta^\vee),
    \]
    proving the first assertion. Let $\nu\in\operatorname{Supp}_{\mathrm{sat}}(\lambda,\mu)$. Both $(\lambda,\mu,\nu)$ and $(\mu,\lambda,\nu)$ belong to $\Gamma_3$. By its semigroup property \cite[Section~3]{BrownKumar2014}, their sum
    \[
    (\lambda+\mu,\mu+\lambda,2\nu)=(2\Lambda,2\Lambda,2\nu)
    \]
    also belongs to $\Gamma_3$. Thus, for some positive integer $N$,
    \[
    L(2N\nu)\subseteq L(2N\Lambda)\otimes L(2N\Lambda),
    \]
    so $\nu\in\operatorname{Supp}_{\mathrm{sat}}(\Lambda,\Lambda)$.
\end{proof}

However, for affine Lie algebras $\mathfrak{g}$ the pair poset for $\mathcal{P}(\eta)/\!\sim$ need not have a unique maximal element. And, even for finite-dimensional $\mathfrak{g}$, the pair poset need not demonstrate all possible tensor product embeddings; we explore these facts in the following two examples. 

\newcommand{\posetpairlabel}[2]{
    $(#1,#2)$}
\newcommand{\posettensorlabel}[2]{
    $L(#1)\otimes L(#2)$}
\begin{example}\label{ex:poset:affine-a1}
    Let $\mathfrak{g}=A_1^{(1)}$ and $\eta=2\Lambda_0+3\Lambda_1$. Figure~\ref{fig:poset:affine-a1} compares the pair poset with support and saturated support containment. The pair poset has three maximal elements and does not account for all support containments.

    The order is computed by evaluating at $\alpha_i^\vee+kK$, for $i=0,1$, $k\geq0$, and $K=\alpha_0^\vee+\alpha_1^\vee$. This reduces each comparison to non-negativity of two quadratic polynomials on $\mathbb{Z}_{\geq0}$. For the non-trivial pairs, Brown--Kumar's formulas determine the first constituents of the three possible $\delta$-strings \cite[Lemmas~5.2--5.3 and Theorem~6.1]{BrownKumar2014}. Their lowest conformal weights are positive, so all subsequent depths occur by \cite[Lemma~4.1(a) and Proposition~4.2]{BrownKumar2014}.

\end{example}

\begin{figure}[htbp]
    \centering
    \newcommand{\finiteexamplenodes}[1]{
        \node (A) at (270:2.4) {#1{0}{\Lambda_1+2\Lambda_2+\Lambda_3}};
        \node (B) at (210:2.4) {#1{\Lambda_3}{\Lambda_1+2\Lambda_2}};
        \node (F) at (330:2.4) {#1{2\Lambda_2+\Lambda_3}{\Lambda_1}};
        \node (E) at (150:2.4) {#1{2\Lambda_2}{\Lambda_1+\Lambda_3}};
        \node (C) at (30:2.4) {#1{\Lambda_2}{\Lambda_1+\Lambda_2+\Lambda_3}};
        \node (D) at (90:2.4) {#1{\Lambda_2+\Lambda_3}{\Lambda_1+\Lambda_2}};}
    \newcommand{\finiteexamplecommon}{
        \draw[common] (A) -- (B);
        \draw[common] (A) -- (F);}
    \newcommand{\finiteexamplerelations}{
        \draw[relation] (B) -- (E);
        \draw[relation] (F) -- (E);
        \draw[relation] (C) -- (D);
        \draw[relation] (B) -- (C);
        \draw[relation] (F) -- (C);
        \draw[relation] (E) -- (D);}
    \tikzset{pairvertex/.style={rectangle,fill=white,align=center,
        inner xsep=2pt,inner ysep=2pt,font=\footnotesize},
        common/.style={relation},
        relation/.style={-{Stealth[length=1.6mm]},line width=.7pt}}
    \begin{minipage}[b]{.48\textwidth}
    \centering
    \begin{tikzpicture}[x=.90cm,y=.90cm,every node/.style=pairvertex]
    \path[use as bounding box] (-4,-3) rectangle (4,3);
    \finiteexamplenodes{\posetpairlabel}
    \finiteexamplecommon
    \finiteexamplerelations
    \end{tikzpicture}
    \subcaption{The pair poset.}
    \end{minipage}\hfill
    \begin{minipage}[b]{.48\textwidth}
    \centering
    \begin{tikzpicture}[x=.90cm,y=.90cm,every node/.style=pairvertex]
    \path[use as bounding box] (-4,-3) rectangle (4,3);
    \finiteexamplenodes{\posettensorlabel}
    \finiteexamplecommon
    \finiteexamplerelations
    \draw[relation,dashed,line width=1pt] (E) -- (C);
    \end{tikzpicture}
    \subcaption{Module inclusion.}
    \end{minipage}
    \caption{Finite type $A_3$, with total $\Lambda_1+2\Lambda_2+\Lambda_3$. (a) shows the cover relations of the pair poset. (b) shows module inclusion. In particular, the module inclusion not implied by the pair poset is shown as a dashed arrow.}
    \label{fig:poset:finite-a3}
    \end{figure}
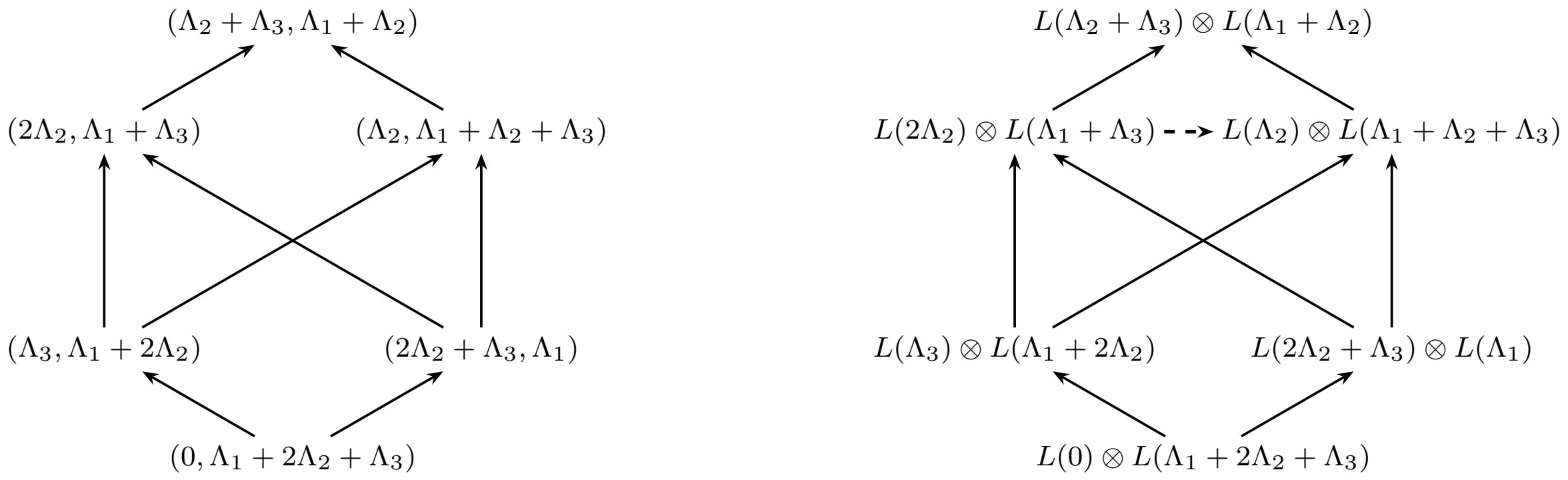

\begin{example} \label{ex:poset:finite-a3}    Similarly, in finite type $A_3$, the pair poset is not a necessary criterion for module inclusion, as illustrated for $\eta=\Lambda_1+2\Lambda_2+\Lambda_3$ in Figure~\ref{fig:poset:finite-a3} using the Littlewood--Richardson rule.

\end{example}

In the infinite-dimensional symmetrizable setting, the poset $\mathcal{P}(\eta) / \! \sim$ relies on checking infinitely many comparisons on real positive coroots. However, in the affine Lie algebra case the root system is much more structured via the loop algebra construction, as any real coroot can be obtained by appropriately shifting a finite set of coroots by some multiple of the central element $K$. Motivated by this, we define 
$$
\mathfrak{h}_{\mathrm{sm}}:=\{K\} \sqcup \{\beta^\vee : \beta\in\Phi^+_{re},\ K-\beta^\vee\in Q^\vee_+\},
$$
where $Q^\vee_+=\sum_i\mathbb Z_{\geq0}\alpha_i^\vee$. Thus we take the central element along with those positive real coroots whose coefficients are bounded by the coefficients of $K$, and refer to these as \textit{small elements} of $\mathfrak{h}$. Using this finite set, we define the following new order on pairs $\mathcal{P}(\eta)$. 

\begin{definition} \label{smallorder} For two pairs $(\lambda, \mu), (\lambda', \mu') \in \mathcal{P}(\eta)$, we write
$$
(\lambda,\mu)\preceq_{\mathrm{sm}}(\lambda',\mu')
$$ if
    \[
    \min\{\lambda(h),\mu(h)\}\leq
    \min\{\lambda'(h),\mu'(h)\} \  \forall
     h\in \mathfrak{h}_{\mathrm{sm}}.
    \]
    We call this the small order on $\mathcal{P}(\eta)$.
    
\end{definition}

    \begin{figure}[p]
    \centering
    \newcommand{\affineexamplenodes}[1]{
        \node (A) at (0,0) {#1{0}{2\Lambda_0+3\Lambda_1}};
        \node (D) at (0,1.2) {#1{2\Lambda_0}{3\Lambda_1}};
        \node (B) at (-1.25,2.4) {#1{\Lambda_0}{\Lambda_0+3\Lambda_1}};
        \node (C) at (1.25,2.4) {#1{\Lambda_1}{2\Lambda_0+2\Lambda_1}};
        \node (F) at (1.25,4) {#1{2\Lambda_1}{2\Lambda_0+\Lambda_1}};
        \node (E) at (0,5.4) {#1{\Lambda_0+\Lambda_1}{\Lambda_0+2\Lambda_1}};}
    \newcommand{\affineexamplecommon}{
        \draw[common] (A) -- (D);
        \draw[common] (A) to[out=165,in=270] (B);
        \draw[common] (A) to[out=15,in=270] (C);
        \draw[common,overlay,draw=black] (A) .. controls (2.66,-0.1) and (2.66,3.5) .. (F);
        \draw[common,overlay,draw=black] (A) .. controls (-2.76,0.25) and (-2.76,5.4) .. (E);}
    \newcommand{\affineexampleupper}{
        \draw[relation] (B) -- (E);
        \draw[relation,overlay,draw=black] (C) .. controls (2.73,2.8) and (2.73,5.4) .. (E);}
    \tikzset{pairvertex/.style={rectangle,fill=white,align=center,
        inner xsep=2pt,inner ysep=2pt,font=\footnotesize},
        common/.style={relation},
        relation/.style={-{Stealth[length=1.6mm]},line width=.7pt}}
    \begin{minipage}[b]{.48\textwidth}
    \centering
    \begin{tikzpicture}[x=1.50cm,y=1.10cm,every node/.style=pairvertex]
    \path[use as bounding box] (-2.75,-.55) rectangle (2.75,6);
    \affineexamplenodes{\posetpairlabel}
    \affineexamplecommon
    \affineexampleupper
    \draw[relation] (C) -- (F);
    \end{tikzpicture}
    \subcaption{The pair poset.}
    \end{minipage}\hfill
    \begin{minipage}[b]{.48\textwidth}
    \centering
    \begin{tikzpicture}[x=1.50cm,y=1.10cm,every node/.style=pairvertex]
    \path[use as bounding box] (-2.75,-.55) rectangle (2.75,6);
    \affineexamplenodes{\posetpairlabel}
    \affineexamplecommon
    \affineexampleupper
    \draw[relation] (C) -- (F);
    \draw[relation] (D) -- (E);
    \draw[relation] (D) .. controls (.05,2.4) and (.05,3.7) .. (F);
    \draw[relation] (F) -- (E);
    \end{tikzpicture}
    \subcaption{The small order.}
    \end{minipage}

    \medskip
    \begin{minipage}[b]{.48\textwidth}
    \centering
    \begin{tikzpicture}[x=1.50cm,y=1.10cm,every node/.style=pairvertex]
    \path[use as bounding box] (-2.75,-.55) rectangle (2.75,6);
    \affineexamplenodes{\posettensorlabel}
    \affineexamplecommon
    \affineexampleupper
    \draw[relation,{Stealth[length=1.6mm]}-{Stealth[length=1.6mm]}] (C) -- (F);
    \draw[relation] (D) -- (B);
    \draw[relation] (D) -- (C);
    \draw[relation] (D) -- (E);
    \draw[relation] (D) .. controls (.05,2.4) and (.05,3.7) .. (F);
    \draw[relation] (F) -- (E);
    \end{tikzpicture}
    \subcaption{Support containment.}
    \end{minipage}\hfill
    \begin{minipage}[b]{.48\textwidth}
    \centering
    \begin{tikzpicture}[x=1.50cm,y=1.10cm,every node/.style=pairvertex]
    \path[use as bounding box] (-2.75,-.55) rectangle (2.75,6);
    \affineexamplenodes{\posettensorlabel}
    \affineexamplecommon
    \affineexampleupper
    \draw[relation,{Stealth[length=1.6mm]}-{Stealth[length=1.6mm]}] (C) -- (F);
    \draw[relation] (D) -- (C);
    \draw[relation] (D) -- (E);
    \draw[relation] (D) .. controls (.05,2.4) and (.05,3.7) .. (F);
    \draw[relation] (F) -- (E);
    \end{tikzpicture}
    \subcaption{Saturated support containment.}
    \end{minipage}
    \caption{Comparisons for total $2\Lambda_0+3\Lambda_1$. All nonreflexive relations are shown, with identical vertex positions in all four panels. In the support panels, arrows mean containment of supports and double arrows mean equality; comparisons are taken at integral $\delta$-depth.}
    \label{fig:poset:affine-a1}
    \end{figure}
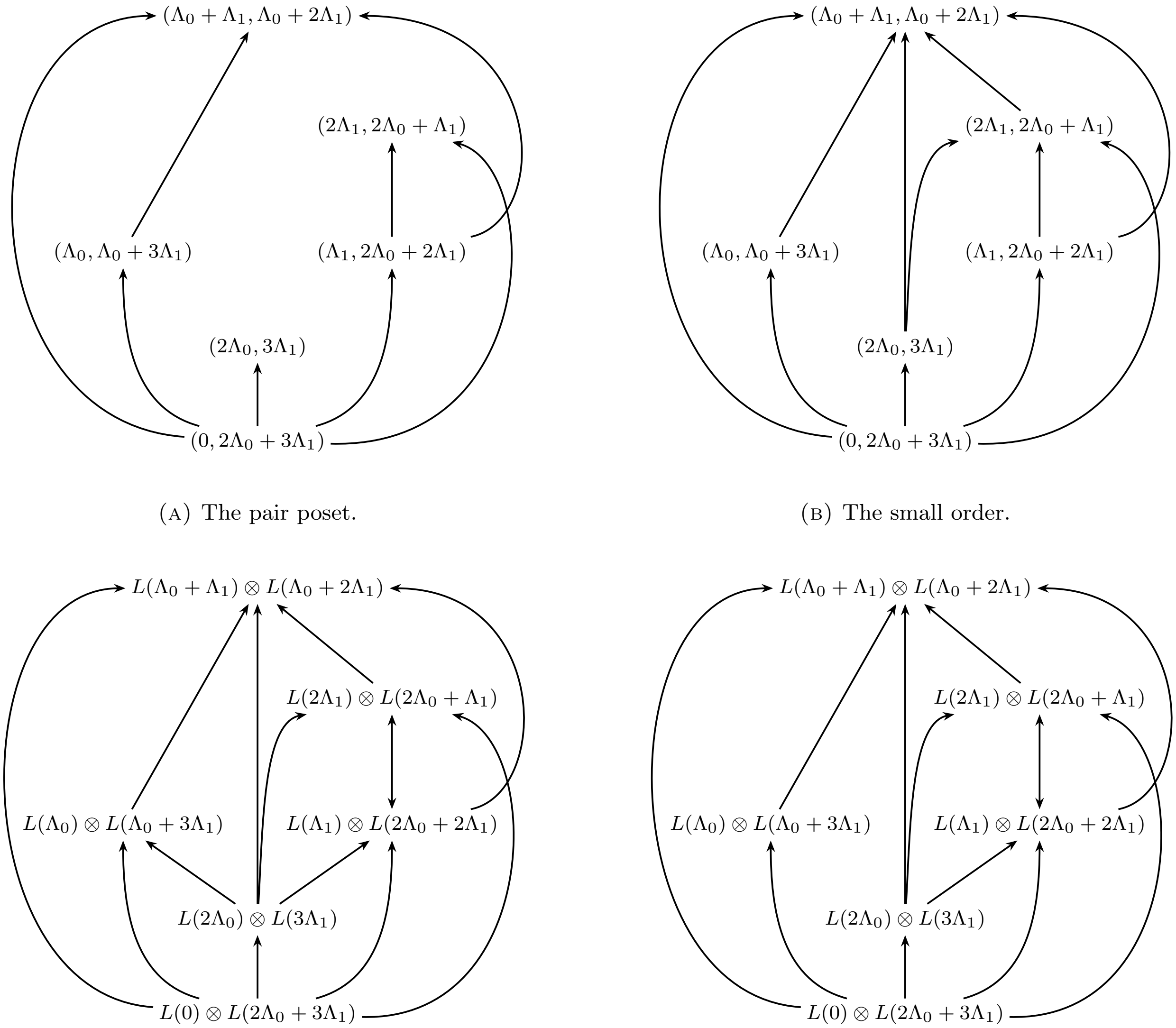
    \clearpage

\begin{prop}\label{prop:orders}
    For an affine Lie algebra $\mathfrak{g}$, the preorders $\preceq$ and $\preceq_{\mathrm{sm}}$ have the same equivalence classes, and
    \[
    (\lambda,\mu)\preceq(\lambda',\mu')
    \quad\Longrightarrow\quad
    (\lambda,\mu)\preceq_{\mathrm{sm}}(\lambda',\mu').
    \]
    The converse does not hold in general.
\end{prop}

\begin{proof}
   Assume $(\lambda, \mu) \preceq (\lambda',\mu')$. Set $\nu=\lambda-\mu$, $\nu'=\lambda'-\mu'$. For $\beta^\vee \in \mathfrak{h}_{\mathrm{sm}}$ a real positive coroot, of course $|\nu(\beta^\vee)| \geq |\nu'(\beta^\vee)|$, so all that remains to check is the comparison on $K$. But taking any real positive coroot $\beta^\vee=\gamma^\vee+kK$, we can divide by $k$ and send $k \to \infty$ to see that $|\nu(K)| \geq |\nu'(K)|$. Thus $(\lambda, \mu) \preceq_{\mathrm{sm}} (\lambda', \mu')$.

    For the equivalence classes, we apply a simplification of the argument in Lemma~\ref{lem:poset:equivalence}. For a proper shortest path, we take the sum of its simple coroots; this is bounded by $K$ and is a real coroot as the subdiagram is of finite type. If the path is the whole diagram, take $K$ instead. Only the endpoints contribute, giving the same contradiction. Transfers by elements of $P^+_{sing}$ and interchanging the factors preserve all comparisons, so the equivalence classes agree.

    Finally, in Example~\ref{ex:poset:affine-a1}, we have
    \[
    (2\Lambda_0,3\Lambda_1)\preceq_{\mathrm{sm}}
    (\Lambda_0+\Lambda_1,\Lambda_0+2\Lambda_1).
    \]
    At $\alpha_0^\vee+2K$, however, the minima are $6$ and $5$, so the comparison does not hold for $\preceq$.
\end{proof}

While in the remainder of the paper we study primarily the original order $\preceq$, the previous proposition suggests the following question on the small order. 

\begin{problem}
    For an affine Lie algebra $\mathfrak{g}$, does $(\lambda,\mu)\preceq_{\mathrm{sm}}(\lambda',\mu')$ imply
    \[
    L(\lambda)\otimes L(\mu)\hookrightarrow L(\lambda')\otimes L(\mu')
    \]as $\mathfrak{g}$-modules?
\end{problem}

\begin{rem} \label{SmallRemark}
During the preparation of this note, it was suggested by ChatGPT 6 Astra that a proof of support containment along $\preceq_{\mathrm{sm}}$ for type $A_1^{(1)}$ should follow a similar argument to the proof of Theorem \ref{thm:sl2:support} in what follows. We do not include this here, for brevity, but include a simpler proof of the saturated support containment along $\preceq_{\mathrm{sm}}$ in this case, see Proposition~\ref{prop:small_sat_supp}. Computationally, we have found no obstructions for the stronger module containment along $\preceq_{\mathrm{sm}}$.  
\end{rem}

\section{Support Containment in Affine Type \texorpdfstring{$A_1^{(1)}$}{A1(1)}}\label{sec:affine-sl2}

Throughout this section, let $\mathfrak{g}=\widehat{\mathfrak{sl}}_2$. We prove the following support containment statement, which is Theorem~\ref{thm:intro:support}.

\begin{thm}\label{thm:sl2:support}
    Let $(\lambda,\mu)\preceq(\lambda',\mu')$. Then
    \[
    \operatorname{Supp}(\lambda,\mu)
    \subseteq\operatorname{Supp}(\lambda',\mu').
    \]
\end{thm}

We do this in two steps. First, we establish the weaker saturated support containment; this allows us to compare the $\delta$-maximal components of each tensor product. Second, we use the Virasoro action and its consequences as in Proposition \ref{GKO} to compare the constituents below them.

\subsection{Tensor product components}\label{subsec:BK-essentials}

We recall the results of Brown--Kumar \cite{BrownKumar2014} that explicitly describe the saturated tensor cone and the $\delta$-maximal tensor product components in the case of $\mathfrak{g}=A_1^{(1)}$, using the notation of Section~\ref{sec:prelim}.

We choose the fundamental weights such that $\Lambda_0(d)=\Lambda_1(d)=0$. For $\lambda\in P^+$, write
\[
m_\lambda=\lambda(K),\qquad j_\lambda=\lambda(\alpha_1^\vee),\qquad
\bar\lambda=(m_\lambda-j_\lambda)\Lambda_0+j_\lambda\Lambda_1.
\]
Thus $\lambda=\bar\lambda+\lambda(d)\delta$ and $0\leq j_\lambda\leq m_\lambda$. Since
\[
L(\lambda)\cong L(\bar\lambda)\otimes L(\lambda(d)\delta),
\]
we may without loss of generality work with the assumption that $\lambda(d)=\mu(d)=0$; all results can then use the above isomorphism to accommodate arbitrary shifts by $\delta$. 

For $i=0,1$, write $x_i$ for the fundamental coweight corresponding to $\alpha_i$, as in Section~\ref{sec:prelim}. The following, taken from \cite{BrownKumar2014}, is a significant simplification of the saturated tensor cone inequalities as in Theorem \ref{AffineCone} when restricting to $A_1^{(1)}$. 

\begin{thm}\label{thm:BK_sl2}
    Let $\lambda,\mu,\nu\in P^+$ satisfy $m_\lambda,m_\mu>0$ and $\lambda+\mu-\nu\in Q$. Then $(\lambda,\mu,\nu)\in\Gamma_3$ if and only if, for every $w\in W$ and $i=0,1$,
    \begin{equation}\label{eq:sl2:BK-bound}
    \begin{aligned}
    \nu(wx_i)
    &\leq\min\{\lambda(x_i)+\mu(wx_i),\lambda(wx_i)+\mu(x_i)\}\\
    &=\frac{(\lambda+\mu)(x_i+wx_i)
    -|(\lambda-\mu)(x_i-wx_i)|}{2}.
    \end{aligned}
    \end{equation}
\end{thm}

\begin{proof}
    This is \cite[Theorem~7.3]{BrownKumar2014}, together with the identity $\min\{A,B\}=(A+B-|A-B|)/2$. 
\end{proof}

The following straightforward calculations will be used in Section~\ref{subsec:sl2-proof} to apply these inequalities. 
\begin{lem}\label{lemma:w_action_sl2}
    For $t\in\mathbb{Z}_{\geq 0}$, set $w_t=(s_1s_0)^t$, $u_t=s_0(s_1s_0)^t$, $y_t=(s_0s_1)^t$, and $v_t=s_1(s_0s_1)^t$. Then
    \[
    \begin{aligned}
    x_0-w_tx_0&=t\alpha_1^\vee+t^2K,&
    x_0-u_tx_0&=-(t+1)\alpha_1^\vee+(t+1)^2K,\\
    x_1-v_tx_1&=(t+1)\alpha_1^\vee+t(t+1)K,&
    x_1-y_tx_1&=-t\alpha_1^\vee+t(t+1)K.
    \end{aligned}
    \]
    In particular, for every $w\in W$ and $i=0,1$, the element $x_i-wx_i$ is zero or a positive integer multiple of a positive real coroot.
\end{lem}

Next, let $\lambda(d)=0$ and $m_\lambda>0$. By \cite[Lemma~5.2]{BrownKumar2014}, for every $k\in\mathbb Z$ there is a unique integer $n_\lambda(k)$ such that
\[
\lambda+k\alpha_1+n_\lambda(k)\delta\in P_{max}(\lambda).
\]

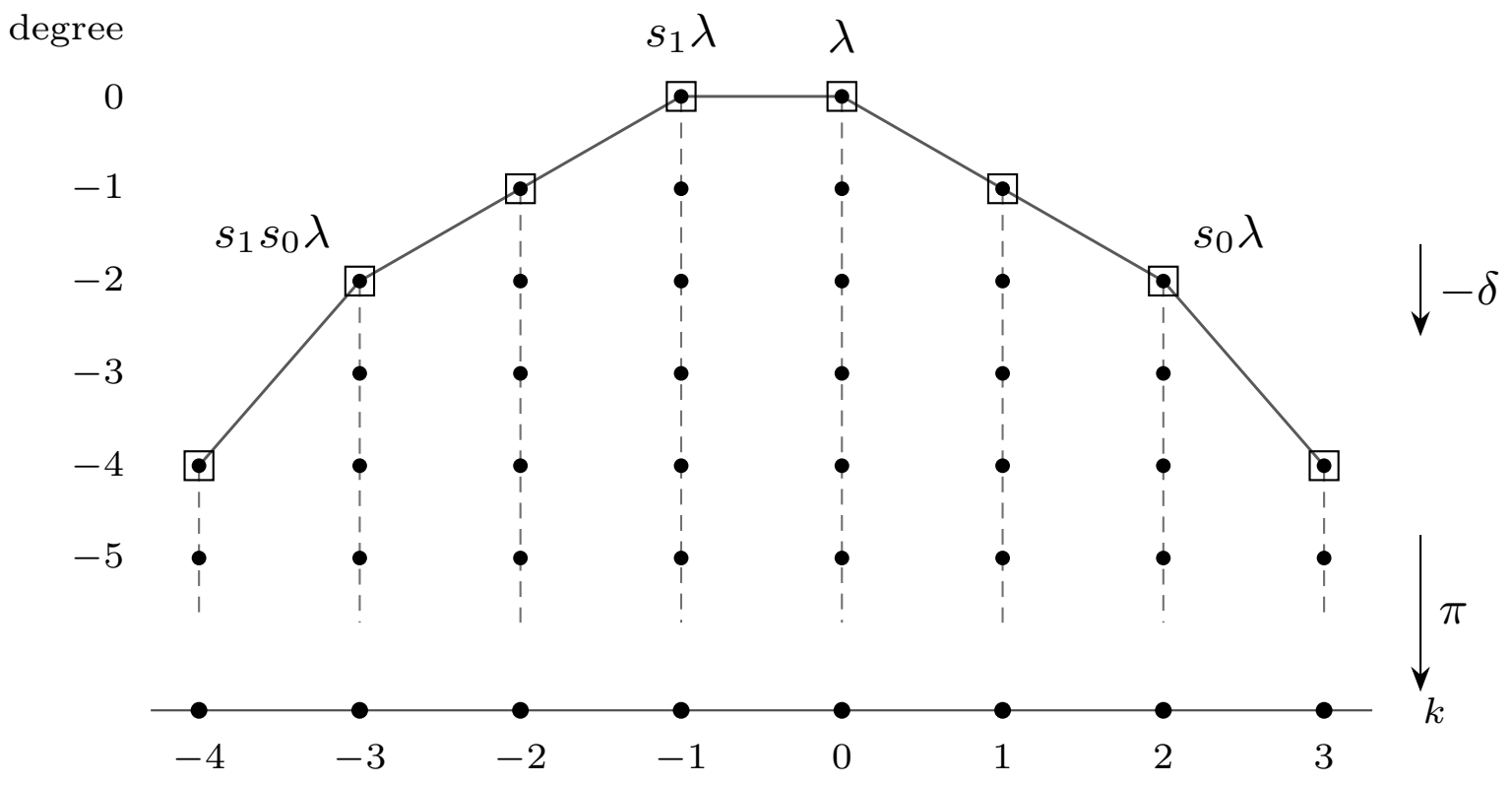
\begin{figure}[htbp]
    \centering
    \begin{tikzpicture}[x=1.08cm,y=.62cm,draw=black,text=black,font=\small,
        maximal/.style={draw=black,rectangle,minimum size=5.5pt,inner sep=0pt}]
        \foreach \r in {0,...,5} {
            \node[anchor=east,font=\scriptsize] at (-4.35,-\r) {$\the\numexpr-\r\relax$};
        }
        \node[anchor=east,font=\scriptsize] at (-4.35,.72) {degree};
        \draw[black!65,line width=.55pt] (-4,-4)--(-3,-2)--(-2,-1)--(-1,0)
             --(0,0)--(1,-1)--(2,-2)--(3,-4);
        \foreach \k/\top in {-4/4,-3/2,-2/1,-1/0,0/0,1/1,2/2,3/4} {
            \draw[black!55,densely dashed] (\k,-\top)--(\k,-5.7);
            \foreach \r in {\top,...,5} \fill[black] (\k,-\r) circle (1.4pt);
            \node[maximal] at (\k,-\top) {};
        }
        \node[above=5pt] at (-1,0) {$s_1\lambda$};
        \node[above=5pt] at (0,0) {$\lambda$};
        \node[above left=2pt] at (-3,-2) {$s_1s_0\lambda$};
        \node[above right=2pt] at (2,-2) {$s_0\lambda$};
        \draw[-{Stealth[length=1.7mm]}] (3.6,-1.6)--node[right] {$-\delta$} (3.6,-2.6);
        \draw[-{Stealth[length=1.7mm]}] (3.6,-4.75)--node[right] {$\pi$} (3.6,-6.45);
        \draw[black!70] (-4.3,-6.65)--(3.3,-6.65);
        \foreach \k in {-4,...,3} {
            \fill[black] (\k,-6.65) circle (1.6pt);
            \node[below=3pt,font=\scriptsize] at (\k,-6.65) {$\k$};
        }
        \node[anchor=west,font=\scriptsize] at (3.5,-6.65) {$k$};
    \end{tikzpicture}
    \caption{Part of the weight diagram of $L(\lambda)$ for $\lambda=2\Lambda_0+\Lambda_1$. Each vertical string continues in the $-\delta$ direction from its framed $\delta$-maximal weight. The lower row shows $\pi(\nu)=\nu-\nu(d)\delta$, the projection to degree zero, with $k$ denoting the image $\lambda+k\alpha_1$; each $\lambda+k\alpha_1$ has a unique $\delta$-maximal representative $\lambda+k\alpha_1+n_\lambda(k)\delta$.}
    \label{fig:sl2:delta-strings}
\end{figure}

The scaling property below follows from \cite[Lemma~6.2]{BrownKumar2014}.

\begin{lem}\label{lemma:delta_strings}
    For every positive integer $N$ and $k\in\mathbb Z$, we have
    \[
    n_{N\lambda}(Nk)=Nn_\lambda(k).
    \]
\end{lem}

\begin{proof}
    By \cite[Lemma~6.2]{BrownKumar2014}, the weight
    $N\lambda+Nk\alpha_1+Nn_\lambda(k)\delta$ is $\delta$-maximal in $L(N\lambda)$. The assertion follows from the uniqueness of $n_{N\lambda}(Nk)$.
\end{proof}

\begin{samepage}
We recall the description of the $\delta$-maximal tensor product components from \cite[Theorem~6.1]{BrownKumar2014}.

\begin{thm}\label{BK:delta_strings}
    Let $\lambda,\mu\in P^+$ have degree zero and positive levels, and set $m=m_\lambda+m_\mu$. For
    \[
    \bar\nu=(m-j)\Lambda_0+j\Lambda_1,\qquad
    0\leq j\leq m,\qquad j-j_\lambda-j_\mu\in2\mathbb Z,
    \]
    put $k=(j-j_\lambda-j_\mu)/2$. Then the $\delta$-maximal component through $\bar\nu$ is
    \[
    L\bigl(\bar\nu+n_{\lambda,\mu}(\bar\nu)\delta\bigr),
    \qquad
    n_{\lambda,\mu}(\bar\nu)=\min\{n_\lambda(k),n_\mu(k)\}.
    \]
\end{thm}
\end{samepage}

The conditions on $j$ are precisely dominance and $\lambda+\mu-\bar\nu\in Q$.

Finally, we recall the consequences of the GKO action from Section~\ref{sec:prelim} and \cite[Lemma~4.1 and Proposition~4.2]{BrownKumar2014} that will be used to compare constituents below a $\delta$-maximal component. Suppose that $L(\bar\nu+n\delta)$ is $\delta$-maximal in $L(\lambda)\otimes L(\mu)$, where both factors have degree zero and positive levels. In our notation, the lowest conformal weight of the branching space is
\begin{equation}\label{eq:sl2:conformal-weight}
h_{\lambda,\mu}(\bar\nu+n\delta)
=\frac14\left(
\frac{j_\lambda(j_\lambda+2)}{m_\lambda+2}
+\frac{j_\mu(j_\mu+2)}{m_\mu+2}
-\frac{j(j+2)}{m+2}\right)-n.
\end{equation}
Its Virasoro central charge is
\[
c_{\mathrm{Vir}}=
\frac{3m_\lambda m_\mu(m+4)}
{(m_\lambda+2)(m_\mu+2)(m+2)}>0.
\]
Note that $h_{\lambda,\mu}(\bar\nu+n\delta)\geq0$ since the branching space is unitarizable. If it is positive, then
\[
L(\bar\nu+(n-r)\delta)\subseteq L(\lambda)\otimes L(\mu)
\qquad\text{for every }r\in\mathbb Z_{\geq0}.
\]
If it is zero, the same conclusion holds for $r=0$ and $r\geq2$. Since the branching space need not be irreducible, this alone makes no assertion about $r=1$ in the zero-weight case.

\subsection{Proof of Theorem~\ref{thm:sl2:support}}\label{subsec:sl2-proof}
Fix $(\lambda,\mu)\preceq(\lambda',\mu')$. By the normalization above, we may assume all four weights have degree zero. If one of $\lambda,\mu$ has level zero, then $L(\lambda)\otimes L(\mu)\cong L(\lambda+\mu)$, and of course $L(\lambda+\mu)=L(\lambda'+\mu') \subseteq L(\lambda')\otimes L(\mu')$. We may therefore assume $m_\lambda,m_\mu>0$. The comparison at $K$, as in Proposition \ref{prop:orders}, forces $m_{\lambda'},m_{\mu'}>0$ as well. We first prove saturated support containment. 

\begin{prop}\label{prop:sat_sup}
    Let $(\lambda,\mu)\preceq(\lambda',\mu')$. Then
    \[
    \operatorname{Supp}_{\mathrm{sat}}(\lambda,\mu)
    \subseteq\operatorname{Supp}_{\mathrm{sat}}(\lambda',\mu').
    \]
\end{prop}

\begin{proof}
    Write $\eta=\lambda+\mu=\lambda'+\mu'$. Let $\nu\in\operatorname{Supp}_{\mathrm{sat}}(\lambda,\mu)$, so that $(\lambda, \mu, \nu)$ satisfy the inequalities of Theorem~\ref{thm:BK_sl2}. By Lemmas~\ref{lem:poset:formulations} and \ref{lemma:w_action_sl2}, for every $w\in W$ and $i=0,1$,
    \[
    |(\lambda-\mu)(x_i-wx_i)|
    \geq|(\lambda'-\mu')(x_i-wx_i)|.
    \]
    Since the total is fixed, the right side of \eqref{eq:sl2:BK-bound} is weakly larger for $(\lambda',\mu')$. Thus $(\lambda',\mu',\nu)\in\Gamma_3$, and hence $\nu\in\operatorname{Supp}_{\mathrm{sat}}(\lambda',\mu')$.
\end{proof}

We include the following as a modification of the previous proposition; see Remark \ref{SmallRemark}.

\begin{prop}\label{prop:small_sat_supp}
    Let $(\lambda, \mu) \preceq_{\mathrm{sm}} (\lambda', \mu')$. Then $\operatorname{Supp}_{\mathrm{sat}}(\lambda,\mu) \subseteq \operatorname{Supp}_{\mathrm{sat}}(\lambda', \mu')$. 
\end{prop}

\begin{proof}
Suppose that $\nu \in \operatorname{Supp}_{\mathrm{sat}}(\lambda, \mu)$, so that $(\lambda,\mu,\nu) \in \Gamma_3$. By Lemma \ref{lemma:w_action_sl2}, for $j \in \{0,1\}$ and $w \in W$, write $x_j-wx_j = m(\alpha_i^\vee+n K)$ for some $m \geq 0$, $n \geq 0$, and $i \in \{0,1\}$. Set $\eta:=\lambda+\mu=\lambda'+\mu'$. Then as $\eta-\nu\in Q^+$, we know that
$$
\eta(K)=\nu(K)
$$
and 
$$
(\eta-\nu)(x_j) \geq 0. 
$$
Substituting $wx_j=x_j-m(\alpha_i^\vee+nK)$ into the saturated tensor cone inequalities as in Theorem \ref{thm:BK_sl2}, we can rearrange to see that 
$$
\lambda(x_j)+\mu(x_j-m(\alpha_i^\vee+nK))-\nu(x_j-m(\alpha_i^\vee+nK)) \geq 0 \implies \mu(\alpha_i^\vee)-n\lambda(K) \leq \frac{(\eta-\nu)(x_j)}{m}+\nu(\alpha_i^\vee)
$$
and similarly 
$$
\lambda(x_{j}-m(\alpha_i^\vee+nK))+\mu(x_j)-\nu(x_j-m(\alpha_i^\vee+nK)) \geq 0 \implies \lambda(\alpha_i^\vee)-n\mu(K) \leq \frac{(\eta-\nu)(x_j)}{m}+\nu(\alpha_i^\vee).
$$
Set $R:=\frac{(\eta-\nu)(x_j)}{m}+\nu(\alpha_i^\vee)$; note that this does not depend on $\lambda$ or $\mu$ independently, but only on their sum $\lambda+\mu=\eta$. Now, if $n\geq1$, using that both $\lambda$ and $\mu$ are dominant weights and that $K=\alpha_0^\vee+\alpha_1^\vee$, we also get the inequalities 
$$
\begin{aligned}
\lambda(\alpha_i^\vee)-n\lambda(K) &\leq 0 \leq R, \\
\mu(\alpha_i^\vee)-n\mu(K) &\leq 0 \leq R.
\end{aligned}
$$
Taking the maximum across these four inequalities, we get that
$$
\operatorname{max}\{\lambda(\alpha_i^\vee), \mu(\alpha_i^\vee)\} - n \operatorname{min}\{\lambda(K), \mu(K)\} \leq R
$$
so using $\eta=\lambda+\mu$ gives 
$$
\eta(\alpha_i^\vee) - \left( \operatorname{min}\{\lambda(\alpha_i^\vee), \mu(\alpha_i^\vee)\}+n \operatorname{min}\{\lambda(K), \mu(K)\} \right) \leq R.
$$
Now, by assumption $(\lambda, \mu) \preceq_{\mathrm{sm}} (\lambda', \mu')$, so $\operatorname{min}\{\lambda(\alpha_i^\vee), \mu(\alpha_i^\vee)\} \leq \operatorname{min}\{\lambda'(\alpha_i^\vee), \mu'(\alpha_i^\vee)\}$ and $\operatorname{min}\{\lambda(K), \mu(K)\} \leq \operatorname{min}\{\lambda'(K), \mu'(K)\}$ by definition, thus
$$
\eta(\alpha_i^\vee) - \left( \operatorname{min}\{\lambda'(\alpha_i^\vee), \mu'(\alpha_i^\vee)\}+n \operatorname{min}\{\lambda'(K), \mu'(K)\} \right) \leq R.
$$
This relation is only in terms of the $\lambda'$ and $\mu'$ terms, so we can undo each of the above simplifications to recover the tensor cone inequalities and see that $(\lambda',\mu',\nu) \in \Gamma_3$, or $\nu \in \operatorname{Supp}_{\mathrm{sat}}(\lambda',\mu')$, as desired. 
\end{proof}

Continuing the proof of Theorem \ref{thm:sl2:support}, now that we know the containment of saturated supports along $\preceq$, we use the scaling property to compare the actual $\delta$-maximal components appearing in $L(\lambda) \otimes L(\mu)$ and $L(\lambda') \otimes L(\mu')$. 

\begin{prop}\label{prop:sl2:string-starts}
    Let $(\lambda,\mu)\preceq(\lambda',\mu')$ be degree-zero pairs of positive-level weights. For every $\bar\nu$ satisfying the conditions of Theorem~\ref{BK:delta_strings}, we have
    \[
    n_{\lambda,\mu}(\bar\nu)
    \leq n_{\lambda',\mu'}(\bar\nu).
    \]
\end{prop}

\begin{proof}
    Set $n=n_{\lambda,\mu}(\bar\nu)$ and $n'=n_{\lambda',\mu'}(\bar\nu)$. By Theorem~\ref{BK:delta_strings} and Lemma~\ref{lemma:delta_strings}, the maximal shift through $N\bar\nu$ in $L(N\lambda')\otimes L(N\mu')$ is $n_{N\lambda',N\mu'}(N\bar\nu)=Nn'$ for every positive integer $N$. Since $L(\bar\nu+n\delta)$ occurs in the unprimed tensor product, Proposition~\ref{prop:sat_sup} gives a positive integer $N$ such that $L(N\bar\nu+Nn\delta)\subseteq L(N\lambda')\otimes L(N\mu')$. Hence $Nn\leq Nn'$, proving the assertion.
\end{proof}

It remains to compare the constituents below these maximal shifts. The only possible obstruction comes from zero lowest conformal weight $h_{\lambda,\mu}(\bar\nu+n\delta)$ as in \eqref{eq:sl2:conformal-weight}.

\begin{lem}\label{lem:sl2:zero-conformal-weight}
    Let $\lambda,\mu$ have degree zero and positive levels, and let $L(\bar\nu+n\delta)$ be a $\delta$-maximal component of their tensor product. Then
    \[
    h_{\lambda,\mu}(\bar\nu+n\delta)=0
    \]
    if and only if $n=0$ and, for some $i\in\{0,1\}$,
    \[
    \lambda=m_\lambda\Lambda_i,\qquad
    \mu=m_\mu\Lambda_i,\qquad
    \bar\nu=(m_\lambda+m_\mu)\Lambda_i.
    \]
\end{lem}

\begin{proof}
    Set
    \[
    s=j_\lambda+j_\mu,\qquad
    a=m_\lambda-j_\lambda,\qquad b=m_\mu-j_\mu,\qquad
    A=\frac{j_\lambda(j_\lambda+2)}{m_\lambda+2},\qquad
    B=\frac{j_\mu(j_\mu+2)}{m_\mu+2},
    \]
    and write $H(x)=x(x+2)/(m+2)$. Since $\bar\nu+n\delta$ is a weight of the tensor product,
    \[
    \lambda+\mu-\bar\nu-n\delta
    =-n\alpha_0+\left(\frac{s-j}{2}-n\right)\alpha_1
    \in\mathbb Z_{\geq0}\alpha_0+\mathbb Z_{\geq0}\alpha_1.
    \]
    Hence $n\leq0$ and $s-j\geq2n$. A direct calculation gives
    \begin{equation}\label{eq:sl2:nonnegative-identity}
    A+B-H(s)=
    \frac{(aj_\mu-bj_\lambda)^2
    +2aj_\mu(j_\mu+a+2)+2bj_\lambda(j_\lambda+b+2)}
    {(m_\lambda+2)(m_\mu+2)(m+2)}
    \geq0.
    \end{equation}
    Suppose the conformal weight is zero. Then $A+B-H(j)=4n$. If $n<0$, the preceding inequality forces $j>s$. Put $e=j-s>0$. We have $e\leq-2n$ and
    \[
    4n\geq H(s)-H(j)
    =-\frac{e(s+j+2)}{m+2}>-2e\geq4n,
    \]
    a contradiction, where the strict inequality uses $s,j\leq m$. Thus $n=0$. Now $s\geq j$, so
    \[
    0=A+B-H(j)\geq H(s)-H(j)\geq0.
    \]
    Hence $j=s$, and equality in \eqref{eq:sl2:nonnegative-identity} gives $aj_\mu=bj_\lambda=0$. Since both levels are positive, either $j_\lambda=j_\mu=0$, or $a=b=0$. These are precisely the two cases in the statement. Conversely, each case gives $n=0$ and zero conformal weight by \eqref{eq:sl2:conformal-weight}.
\end{proof}

In these two cases, the depth-one constituent is indeed absent.

\begin{lem}\label{lem:sl2:Cartan-gap}
    For positive integers $r,s$ and $i=0,1$, we have
    \[
    L((r+s)\Lambda_i-\delta)
    \not\subseteq L(r\Lambda_i)\otimes L(s\Lambda_i).
    \]
\end{lem}

\begin{proof}
    First let $i=0$. The degree-zero subspace of each factor is trivial as an $\mathfrak{sl}_2$-module, and its depth-one subspace is the adjoint module, obtained by applying $\mathfrak{sl}_2\otimes t^{-1}$ to the highest weight vector. Thus the depth-one subspace of the tensor product is the direct sum of two adjoint modules. It has no $\mathfrak{sl}_2$-invariant vector, whereas a highest weight vector of weight $(r+s)\Lambda_0-\delta$ would be invariant. This proves the assertion for $i=0$. The automorphism interchanging the affine nodes gives the case $i=1$, up to one-dimensional twists, which preserve the assertion.
\end{proof}

We can now prove support containment without saturation.

\begin{proof}[Proof of Theorem~\ref{thm:sl2:support}]
    Let $L(\bar\nu+b\delta)$ be a constituent of $L(\lambda)\otimes L(\mu)$, where $\bar\nu$ has degree zero and $b\in\mathbb Z$. The possible values of $j=j_{\bar\nu}$ depend only on the total, so both $n=n_{\lambda,\mu}(\bar\nu)$ and $n'=n_{\lambda',\mu'}(\bar\nu)$ are defined. Proposition~\ref{prop:sl2:string-starts} gives $b\leq n\leq n'$. If the lowest conformal weight at $L(\bar\nu+n'\delta)$ in $L(\lambda')\otimes L(\mu')$ is positive, the Virasoro argument gives every constituent below it, including $L(\bar\nu+b\delta)$. Suppose instead that this conformal weight is zero. Lemma~\ref{lem:sl2:zero-conformal-weight} gives $n'=0$ and $\bar\nu=\eta=m\Lambda_i$ for some $i=0,1$, with $\lambda',\mu'$ multiples of $\Lambda_i$. Since the total is fixed and all node coefficients are non-negative, $\lambda,\mu$ are also multiples of $\Lambda_i$. Their Cartan component has shift zero. Lemma~\ref{lem:sl2:Cartan-gap} excludes $b=-1$ from $L(\lambda)\otimes L(\mu)$. Thus $b=0$ or $b\leq-2$, and both possibilities occur in $L(\lambda')\otimes L(\mu')$ by the Virasoro argument. This proves the theorem.
\end{proof}

\begin{rem}\label{rem:sl2:twisted}
    Brown--Kumar also treat type $A_2^{(2)}$. Their Theorem~8.6 gives the same form of saturated tensor cone inequalities, while Theorem~8.4 and Lemma~8.5 concern $\delta$-maximal components and scaling \cite{BrownKumar2014}.
    The proof of Proposition~\ref{prop:sat_sup} extends to this type. Indeed, use the labeling with
    $\alpha_1(\alpha_0^\vee)=-1$ and $\alpha_0(\alpha_1^\vee)=-4$, and put $H=2\alpha_0^\vee+\alpha_1^\vee$. For $t\in\mathbb Z$ put $w_t=(s_1s_0)^t$ and $u_t=s_0w_t$. The corresponding displacements are
    \[
    \begin{aligned}
    x_0-w_tx_0&=\frac t2(tH+\alpha_1^\vee),&
    x_0-u_tx_0&=\frac{t+1}{2}((t+1)H-\alpha_1^\vee),\\
    x_1-w_tx_1&=t(\alpha_1^\vee+(t-1)H),&
    x_1-u_tx_1&=t((t+1)H-\alpha_1^\vee).
    \end{aligned}
    \]
    The real coroots are
    \[
    \{\pm\alpha_0^\vee+rH:r\in\mathbb Z\}
    \ \cup\
    \{\pm\alpha_1^\vee+2rH:r\in\mathbb Z\}.
    \]
    Each non-zero displacement is again a positive multiple of a positive real coroot. The same absolute-difference comparison therefore applies. This gives saturated support containment in type $A_2^{(2)}$; we do not address ordinary support containment in this type.
\end{rem}

\section*{Acknowledgments}

TG was supported by the Australian Government through the Australian Research Council's Discovery Projects funding scheme (project DP230102982). TG thanks Ghislain Fourier and Daisuke Sagaki for many fruitful discussions on Schur positivity and related topics.

\section*{Use of artificial intelligence}

During the preparation of this manuscript, the authors used ChatGPT 6
for proofreading, improving the readability and style of the text,
preparing TikZ figures and writing SageMath code for the verification
of Example~\ref{ex:poset:affine-a1}. After establishing the main
results of this paper, the authors used ChatGPT 6 Astra to investigate
support containment along the small order
(Definition~\ref{smallorder}). The proof of
Proposition~\ref{prop:small_sat_supp} was developed in the course
of this investigation. The authors have checked all arguments and
take full responsibility for the mathematical statements and the
contents of this manuscript.

\newpage

\printbibliography

\end{document}